\documentclass[11pt]{amsart}
\usepackage{amsmath,amssymb,amsthm,mathtools,microtype,tikz-cd}
\usepackage[letterpaper,textwidth=6.1in,textheight=8.85in,centering]{geometry}
\usepackage{hyperref}
\hypersetup{colorlinks=true,linkcolor=blue,citecolor=blue,urlcolor=blue,
 pdftitle={The Lie bracket on the Goodwillie spectral sequence}}
\newtheorem{theorem}{Theorem}[section]
\newtheorem{lemma}[theorem]{Lemma}
\newtheorem{proposition}[theorem]{Proposition}
\newtheorem{corollary}[theorem]{Corollary}

\newtheorem*{mainthm}{Main Theorem}
\theoremstyle{remark}

\theoremstyle{plain}
\newcommand{\Sp}{\mathrm{Sp}}
\newcommand{\Sps}{\mathcal S_*}
\newcommand{\fib}{\operatorname{fib}}
\newcommand{\cofib}{\operatorname{cofib}}
\newcommand{\Lie}{\mathsf{Lie}}
\newcommand{\Free}{\mathsf{Free}}
\newcommand{\sLie}{\mathsf{sLie}}
\newcommand{\Map}{\operatorname{Map}}
\newcommand{\id}{\mathrm{id}}
\newcommand{\colim}{\operatorname*{colim}}

\allowdisplaybreaks[1]
\title{The Lie bracket on the Goodwillie spectral sequence}
\author{Connor Malin}
\date{}
\begin{document}
\begin{abstract}
We construct a canonical Lie algebra structure on the Goodwillie spectral sequence for $\pi_*\Omega X$. We show its first-page bracket is induced by the bracket of the free spectral Lie algebra on $\Sigma^\infty X [-1]$. We establish a vanishing result for the bracket on the Goodwillie spectral sequence of a sphere.
\end{abstract}
\maketitle

\section{Introduction}
The Samelson product of a simply connected pointed space $X$,
\[
 \mu:\Omega X\wedge\Omega X\xrightarrow{aba^{-1}b^{-1}}\Omega X,
\]
induces a graded Lie algebra structure on $\pi_*\Omega X$ \cite[Theorem B]{Hilton}, i.e. it defines a bilinear bracket satisfying graded antisymmetry and the graded Jacobi identity. The Goodwillie tower \cite{Goodwillie} of the functor $\Omega$ gives a spectral sequence $E_r^{p,i}(X)$ strongly converging to $\pi_*\Omega X$, which we call the \emph{shifted Goodwillie spectral sequence}. Here $p$ is homotopical degree and $i$ is filtration degree.

The layers of the tower, identified by Johnson and Arone--Mahowald \cite{AM,Johnson}, are captured by the shifted spectral Lie operad \cite{Ching}. Write $\sLie=B\mathsf{Com}^\vee$ and $\Lie$ for its operadic suspension,
\[
 \Lie=\sLie \otimes S_1
\]
where $S_1(n)$, as a $\Sigma_n$-spectrum, is $F_\Sp((\mathbb{S}^{-1})^{\otimes n},\mathbb{S}^{-1})$ and its operad structure is via the endomorphism object of
$\mathbb S^{-1}$ \cite[Corollary~4.7.1.40]{LurieHA}
with respect to the left tensoring of $\Sp$ over
symmetric sequences \cite[p.~79]{BrantnerThesis}. Combining the cited work, there is an isomorphism of graded abelian groups
\[
E_1^{p,n}(X)\cong\pi_p\bigl(\Free_\Lie(\Sigma^\infty X[-1])_n\bigr).
\]
The choice of a generator $x \in \pi_0(\Lie(2))$ induces a graded Lie algebra structure on $\pi_\ast(X)$ when $X$ is a spectral Lie algebra.

\begin{mainthm}
Let $X$ be a simply connected pointed space. The shifted Goodwillie spectral sequence of $X$ admits natural bilinear brackets
\[
 E_r^{p,i}(X)\otimes E_r^{q,j}(X)\longrightarrow E_r^{p+q,i+j}(X).
\]
\begin{enumerate}
\item The first page, with its bracket, is isomorphic to $\pi_\ast \Free_\Lie(\Sigma^\infty X[-1])$ as a bigraded Lie algebra.
\item On every page the bracket satisfies graded antisymmetry and the graded Jacobi identity. The differential $d_r$ has bidegree $(-1,r)$ and satisfies
\[
 d_r[x,y]=[d_rx,y]+(-1)^p[x,d_ry],\qquad x\in E_r^{p,i}(X).
\]
\item The spectral sequence converges strongly to $\pi_*\Omega X$ as a Lie algebra.
\end{enumerate}
\end{mainthm}

\subsection{Related Work}
The interplay between spectral Lie operad actions and the Goodwillie spectral sequence was investigated by Behrens \cite{Behrens}, who used the operadic bimodule structures of Arone--Ching \cite{AroneChing} to study the Goodwillie spectral sequence for spheres and its interaction with the EHP sequence. Walter \cite[\S8.1]{Walter} showed that the rational Goodwillie spectral sequence is a spectral sequence of Lie algebras; at higher chromatic heights this follows from Heuts's Lie algebra model of unstable $v_n$-periodic homotopy theory \cite{HeutsPeriodic}. 

Most closely related to this paper is Kosanovi\'c's \cite{Kosanovic} geometric comparison of the Samelson and spectral Lie brackets. She has work in preparation \cite{KosanovicInPreparation} on a geometric construction of the Lie algebra structure on the shifted Goodwillie spectral sequence.

\subsection*{AI Usage}
This paper was the result of back-and-forth conversation with a publicly available AI model. In particular, the AI was prompted with the draft of another paper I am writing on a related topic and the question ``Can a similar argument prove the shifted GSS is a spectral sequence of Lie algebras?'' It correctly adapted the proof to show the shifted GSS is a spectral sequence of Lie algebras.

After a further prompt, it claimed it had found a proof of the $E_1$-page identification (as Lie algebras) based on Kosanovi\'c's comparison of different Lie brackets on cross-effects \cite{Kosanovic}. While I expect the proof it generated was correct, I didn't consider myself expert enough to verify the crucial point: that Kosanovi\'c's comparison could be chosen to be $\Sigma_i \times \Sigma_j$-equivariant. Instead, I prompted it until it generated a proof which used the right Lie module structure on derivatives. I then substantially simplified the proof to its current form.

\section{Pairings of Goodwillie filtrations}\label{sec:multiplicative}
Unless otherwise specified, functors are defined on pointed spaces $\Sps$ with values in $\Sps$ or $\Sp$. Furthermore, we assume they are finitary, i.e. preserve filtered colimits. Write $P_nQ$ for the $n$-excisive approximation to $Q$, call a map a $P_n$-equivalence if applying $P_n$ gives an equivalence, and say $Q$ is $a$-reduced if $P_{a-1}Q\simeq *$. We use the following facts.

\begin{lemma}\label{standard}
\leavevmode
\begin{enumerate}
\item $P_n$ preserves finite limits.
\item If $f:Q\to Q'$ is a $P_i$-equivalence and $J$ is $j$-reduced, then $f\wedge J$ is a $P_{i+j}$-equivalence ($\otimes$ in spectra). 
\end{enumerate}
\end{lemma}
\begin{proof}
The first is well known \cite[\S1]{Goodwillie}. The smash product assertion in spaces is a consequence of \cite[Theorem 3.3.4(4)]{ABFJ} and is standard in spectra. 
\end{proof}

Note that the second item also implies additivity of reducedness (cf.\ \cite[Lemma 6.10]{Goodwillie}). For a reduced functor $Q$, write $D_iQ$ for its $i$th homogeneous layer and put
\[
 R_iQ=\fib(Q\to P_{i-1}Q),\qquad D_iQ=\fib(P_iQ\to P_{i-1}Q).
\]
Then $R_1Q\simeq Q$, $R_iQ$ is $i$-reduced, and $R_iQ\to D_iQ$ is a $P_i$-equivalence with fiber $R_{i+1}Q$. By construction $R_iQ$ is the universal $i$-reduced functor mapping to $Q$.

\begin{proposition}[Pairings of Goodwillie filtrations]\label{filtered}
On reduced finitary functors $\Sps\to\Sps$, the assignment $Q\mapsto R_\bullet Q$ is canonically nonunital lax symmetric monoidal with respect to the pointwise smash product and Day convolution of filtrations. In particular, a natural pairing $\mu:Q\wedge Q'\to Q''$ induces compatible pairings
\[
 R_iQ\wedge R_jQ'\longrightarrow R_{i+j}Q''.
\]
The analogous statement holds for spectrum-valued functors.
\end{proposition}
\begin{proof}
Let $\mathcal F$ be the category of reduced finitary functors with the indicated target, and let $\mathcal{R}$ be the full subcategory of descending towers $U_\bullet$ in $\mathcal F$, indexed by the positive integers, such that $U_i$ is $i$-reduced. It is closed under Day convolution: the $n$th term is a colimit of products $U_i\wedge V_j$ with $i+j\geq n$, which are $n$-reduced by Lemma~\ref{standard} and the subcategory of $n$-reduced functors is closed under
colimits by \cite[Remark~6.1.2.10]{LurieHA}.

Evaluation at $1$ defines a nonunital symmetric
monoidal functor $\mathcal R\to\mathcal F$: since
$1$ is terminal in the indexing category, evaluation
at $1$ agrees with the colimit functor, which is
symmetric monoidal for Day convolution
\cite[Remark~2.2.6.8 and Proposition~2.2.6.16]{LurieHA}.
We claim that $R_\bullet$ is right adjoint to evaluation
at $1$. Write $\operatorname{const} Q$ for the constant
tower on $Q$. By definition, there is a fiber sequence
of towers
\[
R_\bullet Q\longrightarrow\operatorname{const} Q
\longrightarrow (P_{i-1}Q)_{i\geq1}.
\]
Write $\Map(-,-)$ for the mapping space in the category of filtrations. For $U_\bullet\in\mathcal R$, the mapping space
\[
\Map(U_\bullet,(P_{i-1}Q)_{i\geq1})
\]
is contractible: for every $i\geq j$, $\Map(U_i,P_{j-1}Q)$ is contractible by $i$-reducedness, so the end that computes the mapping space is also contractible.

Applying $\Map(U_\bullet,-)$ to the above fiber
sequence therefore gives
\[
\begin{aligned}
\Map(U_\bullet,R_\bullet Q)
&\simeq\Map(U_\bullet,\operatorname{const} Q)\\
&\simeq\Map_{\mathcal F}(\colim_i U_i,Q)\\
&\simeq\Map_{\mathcal F}(U_1,Q).
\end{aligned}
\]

This establishes the desired adjunction.
The right adjoint of a nonunital symmetric monoidal functor is canonically nonunital lax symmetric monoidal \cite[Corollary~7.3.2.7]{LurieHA}. 
\end{proof}

Write $E_r^{p,i}(Q;X)$ for the spectral sequence of the filtration $R_\bullet Q(X)$. It has $E_1^{p,i}(Q;X)=\pi_pD_iQ(X)$ and differential of bidegree $(-1,r)$.

\begin{corollary}[Pairings of Goodwillie spectral sequences]\label{leibniz}
A pairing $\mu:Q\wedge Q'\to Q''$ of reduced finitary functors induces pairings
\[
 E_r^{p,i}(Q;X)\otimes E_r^{q,j}(Q';X)\longrightarrow E_r^{p+q,i+j}(Q'';X)
\]
away from the fringe. The differentials satisfy
\[
 d_r(x\cdot y)=d_rx\cdot y+(-1)^px\cdot d_ry,\qquad x\in E_r^{p,i}(Q;X).
\]
If the spectral sequences converge strongly, the pairing on $E_\infty$ is the associated graded of $\mu_*$ on homotopy groups for the filtrations
\[
 F^i\pi_pQ(X)=\operatorname{im}(\pi_pR_iQ(X)\to\pi_pQ(X)),
\]
and similarly for $Q'$ and $Q''$. The pairing (and its multiplicative convergence) extends to all degrees if the following additional conditions hold: \begin{itemize}
\item The filtration spaces $R_iQ(X)$ are connected.
\item Their fundamental groups $\pi_1R_iQ(X)$ are abelian.
\item The layers $D_iQ(X)$ are connected.
\end{itemize}
The same conditions are required for $Q'$ and $Q''$. In the spectrum-valued case, no additional conditions are needed.
\end{corollary}
\begin{proof}
After evaluation at $X$, choose projectively cofibrant source towers and a projectively fibrant-cofibrant target tower in a reasonable model category of spaces (spectra). Day convolution is a Quillen bifunctor for the projective model structure on filtrations, so the pairing of Proposition~\ref{filtered} can be represented by a map out of a $1$-categorical Day convolution. Now apply \cite[Propositions 5.1 and 5.3, Remark 3.2]{Dugger} in spaces and \cite[Theorem 6.2]{Dugger} in spectra.
\end{proof}

Since $P_i$ preserves finite limits, $P_i\Omega\simeq\Omega P_i\id$ and $R_i\Omega\simeq\Omega R_i\id$. For simply connected $X$, analyticity and the connectivity estimates for the identity \cite[Example 4.3]{GoodwillieII} give strong convergence and show that $R_i\Omega(X)$ and $D_i\Omega(X)$ are $(i-1)$-connected. In particular, the spaces of the filtration are connected loop spaces with abelian fundamental groups, so Corollary~\ref{leibniz} gives a product defined on all degrees.

\section{Identification of the first-page bracket}\label{sec:leading}
\subsection{Reduction to a stable pairing}
For a space-valued functor $Q$, let $A_aQ$ be the
$a$-homogeneous spectrum-valued functor corresponding
to $D_aQ$ under the equivalence between space-valued
and spectrum-valued $a$-homogeneous functors.
Thus, we have a canonical equivalence
\[
 D_aQ\simeq\Omega^\infty A_aQ.
\]
If $Q$ is $a$-reduced, the stable adjoint of
$Q\to P_aQ\simeq\Omega^\infty A_aQ$ induces an equivalence
\begin{equation}\label{eq:leading-stabilization}
 P_a\Sigma^\infty Q\xrightarrow{\sim} A_aQ.
\end{equation}

Indeed, we may write this map as the composite
\[
 P_a\Sigma^\infty Q
 \longrightarrow P_a\Sigma^\infty P_aQ
 \simeq P_a\Sigma^\infty\Omega^\infty A_aQ
 \longrightarrow A_aQ.
\]
The first map is an equivalence by
\cite[Proposition~1.3.1(2)]{AroneChing}.
The last map is an equivalence since it is the counit
of the equivalence between space-valued and
spectrum-valued $a$-homogeneous functors.

\begin{lemma}\label{stable}
A pairing $\mu:Q\wedge Q'\to Q''$ of reduced space-valued functors induces a pairing
\[
 \beta_{i,j}:A_iQ\otimes A_jQ'\longrightarrow A_{i+j}Q''
\]
by applying $P_{i+j}\Sigma^\infty$ to the induced pairing $R_iQ\wedge R_jQ'\to R_{i+j}Q''$. It induces the first-page pairing on homotopy groups of Corollary \ref{leibniz}.
\end{lemma}
\begin{proof}
Put $C_aQ=\cofib(R_{a+1}Q\to R_aQ)$, and let
$e_a:\Sigma^\infty C_aQ\to A_aQ$ be the stable adjoint
of the canonical map $C_aQ\to D_aQ$. The maps
\[
 \Sigma^\infty R_aQ\longrightarrow
 \Sigma^\infty C_aQ\xrightarrow{e_a}A_aQ
\]
are both $P_a$-equivalences: the composite is so by
\eqref{eq:leading-stabilization}, and the first map has
$(a+1)$-reduced fiber. Lemma~\ref{standard} then implies
\[
 \begin{aligned}
 P_{i+j}\Sigma^\infty(R_iQ\wedge R_jQ')
 &\xrightarrow{\sim}
 P_{i+j}\Sigma^\infty(C_iQ\wedge C_jQ')\\
 &\xrightarrow{\sim} P_{i+j}(A_iQ\otimes A_jQ')\\
 &\xrightarrow{\sim} A_iQ\otimes A_jQ'.
 \end{aligned}
\]

Using the above identifications, applying
$P_{i+j}\Sigma^\infty$ to the pairing
$R_iQ\wedge R_jQ'\to R_{i+j}Q''$ induced by Proposition \ref{filtered} defines the pairing $
\beta_{i,j}:A_iQ\otimes A_jQ'\longrightarrow A_{i+j}Q''$. Let us express this using the cofibers. Taking the associated graded of the filtered pairing
yields a map $C_iQ\wedge C_jQ'\to C_{i+j}Q''$
compatible with the quotient maps $R_aQ\to C_aQ$. By the previous discussion,
applying $P_{i+j}\Sigma^\infty$ also defines $\beta_{i,j}$.
Consequently, there is a commutative square
\[
 \begin{tikzcd}[column sep=large]
 \Sigma^\infty C_iQ\otimes\Sigma^\infty C_jQ'
 \arrow[r]\arrow[d,"e_i\otimes e_j"']
 &\Sigma^\infty C_{i+j}Q''\arrow[d,"e_{i+j}"]\\
 A_iQ\otimes A_jQ'\arrow[r,"\beta_{i,j}"']
 &A_{i+j}Q''.
 \end{tikzcd}
\]

It remains to identify the pairing induced by
$\beta_{i,j}$ on homotopy groups with the first-page
pairing which is defined by pairing the relative homotopy groups of the filtration. The fiber sequence
$R_{a+1}Q\to R_aQ\to D_aQ$ induces the canonical
isomorphism $\pi_p(R_aQ,R_{a+1}Q) \cong \pi_p(D_a Q)$, which may be written as the composite
\[
 \pi_p(R_aQ,R_{a+1}Q)
 \longrightarrow\pi_p C_aQ
 \longrightarrow\pi_p D_aQ
\]
(see \cite[\S5.4]{Dugger}).
By adjunction, the map
$C_aQ\to D_aQ\simeq\Omega^\infty A_aQ$
factors as
\[
 C_aQ\longrightarrow\Omega^\infty\Sigma^\infty C_aQ
 \xrightarrow{\Omega^\infty e_a}\Omega^\infty A_aQ.
\]
Thus, the following composite identifies $\pi_p(R_aQ,R_{a+1}Q) \cong \pi_p(A_a Q)$:
\[
 \pi_p(R_aQ,R_{a+1}Q)
 \longrightarrow\pi_p C_aQ
 \longrightarrow\pi_p\Sigma^\infty C_aQ
 \xrightarrow{(e_a)_*}\pi_p A_aQ.
\]
The three maps respect the pairings by
\cite[Exercise~4.2]{Dugger}, symmetric monoidality
of $\Sigma^\infty$, and the preceding commutative
square, respectively.
Thus, $\beta_{i,j}$ induces the first-page pairing.
\end{proof}

\subsection{Derivative pairings as maps of right modules}
Write $\partial_*H$ for the symmetric sequence of derivatives
of a functor $H$ and $\circ$ for the composition product of symmetric
sequences \cite[p.~79]{BrantnerThesis}. We will often implicitly treat a $\Sigma_n$-spectrum as a symmetric sequence concentrated in degree $n$. Recall that when $K,H$
are composable reduced and finitary functors, there is a lax
structure map \cite[Theorem 3.3.2]{BlansBlomChain}
\[
 \partial_*K\circ\partial_*H\to\partial_*(K\circ H)
\]
which endows $\partial_*\id$ with the structure of an operad.
Moreover, the derivatives of functors on $\Sps$ naturally form right
$\partial_*\id$-modules.
Fix an equivalence of operads $\partial_*\id\simeq\sLie$ as
in \cite[Theorem 5.6]{BlansBlomProduct}.

Write $\star$ for the Day convolution product on symmetric
sequences and on right $\partial_*\id$-modules, constructed
in \cite[Definition~4.16]{BlansBlomProduct}. 
By \cite[Proposition~4.17 and the discussion following it]
{BlansBlomProduct}, the Day convolution of right
$\partial_*\id$-modules $A,B$ is given on underlying
symmetric sequences by
\[
 (A\star B)(n)\simeq
 \bigoplus_{i+j=n}
 \operatorname{Ind}^{\Sigma_n}_{\Sigma_i\times\Sigma_j}
 (A(i)\otimes B(j)),
\]
with right-module action given by the composite
\[
 (A\star B)\circ\partial_*\id
 \xrightarrow{\sim}
 (A\circ\partial_*\id)\star(B\circ\partial_*\id)
 \longrightarrow A\star B.
\]
By \cite[Proposition~4.17 and the discussion following it]
{BlansBlomProduct}, the free and forgetful functors are
strong symmetric monoidal with respect to $\star$.
Writing $\mathbf{1}$ for the composition unit of symmetric
sequences, we have
$\mathbf{1}\star\mathbf{1}\simeq\Sigma^\infty_+\Sigma_2$
as symmetric sequences concentrated in arity two.
By \cite[Lemma~4.8 and Definition~4.16]{BlansBlomProduct},
precomposition with a right module $R$ is strong symmetric
monoidal for Day convolution. In particular,
\[
 (\mathbf{1}\star\mathbf{1})\circ R
 \simeq R\star R
\]
as right modules.

For reduced finitary functors $U,V:\Sps\to\Sps$,
consider the natural map
\[
 (U\vee V)^{\wedge 2}
 \xrightarrow{p_U\wedge p_V}U\wedge V
\]
induced by the wedge projections.
The lax structure maps give equivalences
\begin{equation}\label{eq:binary-derivatives}
 \begin{aligned}
 \partial_2((-)^{\wedge 2})
 &\xrightarrow{\sim}
 \partial_2(\Sigma^\infty\circ(-)^{\wedge 2})\\
 &\simeq
 \partial_2((-)^{\otimes 2}\circ\Sigma^\infty)\\
 &\xleftarrow{\sim}
 \partial_2((-)^{\otimes 2}).
 \end{aligned}
\end{equation}
To justify the first equivalence and to relate the lax
chain rule to the identification of the derivatives of
space-valued and spectrum-valued homogeneous functors,
observe that the lax structure map
\begin{equation}\label{eq:stabilization-substitution}
 \partial_*H\simeq
 \partial_*\Sigma^\infty\circ\partial_*H
 \longrightarrow\partial_*(\Sigma^\infty H)
\end{equation}
agrees with the map induced by the stabilization unit
$H\to\Omega^\infty\Sigma^\infty H$, under the chain rule equivalence $\partial_\ast \Omega^\infty\Sigma^\infty H \simeq \mathbf{1} \circ \partial_\ast \Sigma^\infty H \simeq \partial_\ast \Sigma^\infty H$. This follows from naturality of the lax structure maps applied to
$\id\to\Omega^\infty\Sigma^\infty$, whose first derivative
is the identity.
If $H$ is $a$-reduced, composing
\eqref{eq:stabilization-substitution} in arity $a$ with
the derivative of the stable adjoint $\Sigma^\infty H\to A_aH$
gives the identification $\partial_aH\simeq\partial_aA_aH$
induced by $H\to P_aH\simeq\Omega^\infty A_aH$, by
adjunction and naturality of the stable chain rule.
By \eqref{eq:leading-stabilization}, the stable adjoint is
a $P_a$-equivalence, so \eqref{eq:stabilization-substitution}
is an equivalence in arity $a$. This applies to
$(-)^{\wedge 2}$, which is $2$-reduced. The last
equivalence in the zigzag is given by the stable chain rule.

We will now establish a few compatibility results
involving the classification of $a$-homogeneous
spectrum-valued functors by $\Sigma_a$-spectra.
For a symmetric sequence $A$ concentrated in finitely
many positive arities, write 
\[
 (p_!A)(X)=\bigoplus_{n\geq1}
 (A(n)\otimes(\Sigma^\infty X)^{\otimes n})_{h\Sigma_n}.
\]
We use the same notation for the corresponding functor
on spectra, replacing $\Sigma^\infty X$ by $X$.
By \cite[Lemma~3.4.5]{BlansBlomChain}, multilinearizing
the unit of the cross-effects adjunction gives an equivalence
$A\xrightarrow{\sim}\partial_*p_!A$.
Taking $H=R_aQ$ above and using the canonical
equivalences $\partial_aR_aQ\simeq\partial_aQ$
and $A_a(R_aQ)\simeq A_aQ$ gives an identification
$\partial_aQ\simeq\partial_aA_aQ$.
We fix a natural equivalence
\begin{equation}\label{eq:classification}
 p_!(\partial_aQ)\simeq A_aQ
\end{equation}
to be the one whose derivative, precomposed with
the multilinearized unit, is this identification.

We identify $\mathbf{1}\star\mathbf{1}$ with
$\partial_2((-)^{\otimes 2})$ via the canonical equivalences
$\mathbf{1}\star\mathbf{1}\simeq\Sigma^\infty_+\Sigma_2$, $p_!(\Sigma^\infty_+\Sigma_2)(X)\simeq X^{\otimes 2}$,
and the above multilinearized unit.
Transporting this identification along
\eqref{eq:binary-derivatives} gives an identification
\[
 \partial_2((-)^{\wedge 2})
 \simeq\mathbf{1}\star\mathbf{1}.
\]

The wedge inclusions, this identification, the lax chain rule, and wedge
projections thus give a right module map $c_{U,V}$ defined as the composite:
\[
 \begin{aligned}
 \partial_*U\star\partial_*V
 &\longrightarrow
 \partial_*(U\vee V)\star\partial_*(U\vee V)\\
 &\xrightarrow{\sim}
 \partial_2((-)^{\wedge 2})\circ\partial_*(U\vee V)\\
 &\longrightarrow
 \partial_*((-)^{\wedge 2})\circ\partial_*(U\vee V)\\
 &\longrightarrow
 \partial_*((U\vee V)^{\wedge 2})\\
 &\longrightarrow\partial_*(U\wedge V).
 \end{aligned}
\]

The analogous construction for reduced finitary
spectrum-valued functors, using direct sums and tensor
products in place of wedges and smash products, defines
a natural map of right modules with the same notation
\[
 c_{U,V}:\partial_*U\star\partial_*V
 \longrightarrow\partial_*(U\otimes V).
\]

\begin{lemma}\label{stable-product-comparison}
For symmetric sequences $A,B$ concentrated in finitely
many positive arities, the square
\[
\begin{tikzcd}[column sep=large,row sep=large]
 A\star B
 \arrow[r,"\sim"]\arrow[d,"\sim"']
 &\partial_*p_!(A\star B)\arrow[d,"\sim"]\\
 \partial_*p_!A\star\partial_*p_!B
 \arrow[r,"c_{p_!A,p_!B}"']
 &\partial_*(p_!A\otimes p_!B)
\end{tikzcd}
\]
commutes, where the right vertical map is induced by the
canonical equivalence
\[
 p_!(A\star B)\xrightarrow{\sim}p_!A\otimes p_!B.
\]
\end{lemma}

\begin{proof}
By the proof of \cite[Theorem~3.4.1]{BlansBlomChain},
the following square commutes:
\[
\begin{tikzcd}[column sep=large,row sep=large]
 (\mathbf{1}\star\mathbf{1})\circ(A\oplus B)
 \arrow[r,"\sim"]\arrow[d,"\sim"']
 &\partial_*p_!((A\oplus B)^{\star 2})
 \arrow[d,"\sim"]\\
 \partial_*((-)^{\otimes 2})\circ\partial_*p_!(A\oplus B)
 \arrow[r,"\text{lax chain rule}"']
 &\partial_*((p_!(A\oplus B))^{\otimes 2}).
\end{tikzcd}
\]
The right vertical map is induced by the colimit
assembly map
\[
 p_!((\mathbf{1}\star\mathbf{1})\circ(A\oplus B))
 \longrightarrow
 p_!(\mathbf{1}\star\mathbf{1})\circ p_!(A\oplus B)
\]
of \cite[Remark~3.3.14]{BlansBlomChain}.
The left vertical and upper horizontal maps are induced
by the multilinearized units under our chosen
identifications.

Restricting to the ordered $A\star B$ summand by
naturality with respect to the inclusions and projections
of $A$ and $B$ gives the desired square: by the assembly
formula of \cite[Remark~3.3.14]{BlansBlomChain}, the
restriction of the assembly map is precisely the
canonical equivalence
$p_!(A\star B)\simeq p_!A\otimes p_!B$.
\end{proof}

\begin{lemma}\label{unstable-product-comparison}
For reduced finitary functors $U,V:\Sps\to\Sps$,
the following square commutes:
\[
\begin{tikzcd}[column sep=large,row sep=large]
 \partial_*U\star\partial_*V
 \arrow[r,"c_{U,V}"]\arrow[d]
 &\partial_*(U\wedge V)\arrow[d]\\
 \partial_*(\Sigma^\infty U)\star
 \partial_*(\Sigma^\infty V)
 \arrow[r,"c_{\Sigma^\infty U,\Sigma^\infty V}"']
 &\partial_*(\Sigma^\infty U\otimes\Sigma^\infty V).
\end{tikzcd}
\]
The vertical maps are induced by the lax chain rule for
$\Sigma^\infty$.
\end{lemma}

\begin{proof}
By associativity of the lax chain rule and the equivalence
\[
 \Sigma^\infty\circ(-)^{\wedge 2}
 \simeq(-)^{\otimes 2}\circ\Sigma^\infty,
\]
the lax structure maps for the smash-square and tensor-square
functors are compatible with the lax structure maps for
$\Sigma^\infty$.
By construction, the identifications of their binary
derivatives with $\mathbf{1}\star\mathbf{1}$ are compatible
with this comparison.

Since $\Sigma^\infty$ preserves wedges and is symmetric
monoidal, naturality of the lax chain rule with respect
to the wedge inclusions and projections gives the
desired square.
\end{proof}

\begin{proposition}\label{module-pairing}
Let $\mu:Q\wedge Q'\to Q''$ be a pairing of reduced
finitary space-valued functors. Consider the right-module map
\begin{equation}\label{eq:module-bracket}
 b:\partial_*Q\star\partial_*Q'
 \xrightarrow{c_{Q,Q'}}\partial_*(Q\wedge Q')
 \xrightarrow{\partial_*\mu}\partial_*Q''.
\end{equation}
Write
\[
 \widetilde b_{i,j}:
 \partial_iQ\star\partial_jQ'
 \longrightarrow\partial_{i+j}Q''
\]
for its restriction to the $(i,j)$-summand, and
\[
 b_{i,j}:\partial_iQ\otimes\partial_jQ'
 \longrightarrow\partial_{i+j}Q''
\]
for the corresponding $\Sigma_i\times\Sigma_j$-equivariant
map under the induction--restriction adjunction.

Then the following square commutes:
\[
\begin{tikzcd}[column sep=large,row sep=large]
 p_!(\partial_iQ\star\partial_jQ')
 \arrow[r,"p_!(\widetilde b_{i,j})"]
 \arrow[d,"\sim"']
 &p_!(\partial_{i+j}Q'')
 \arrow[d,"\sim"]\\
 A_iQ\otimes A_jQ'
 \arrow[r,"\beta_{i,j}"']
 &A_{i+j}Q''.
\end{tikzcd}
\]
Here $\beta_{i,j}$ is the stable pairing of
Lemma~\ref{stable}, the left vertical equivalence
is obtained from the canonical equivalence
\[
 p_!(\partial_iQ\star\partial_jQ')
 \simeq p_!(\partial_iQ)\otimes p_!(\partial_jQ')
\]
of Lemma~\ref{stable-product-comparison} and
\eqref{eq:classification}, and the right vertical
equivalence is \eqref{eq:classification}.
\end{proposition}

\begin{proof}
Suppose that $U$ is $i$-reduced and $V$ is $j$-reduced.
By Lemma~\ref{unstable-product-comparison} and naturality
of $c_{F,G}$ for spectrum-valued functors, the stable
adjoints $\Sigma^\infty U\to A_iU$ and
$\Sigma^\infty V\to A_jV$ induce a commutative square
\[
\begin{tikzcd}[column sep=large,row sep=large]
 \partial_*U\star\partial_*V
 \arrow[r,"c_{U,V}"]\arrow[d]
 &\partial_*(U\wedge V)\arrow[d]\\
 \partial_*A_iU\star\partial_*A_jV
 \arrow[r,"c_{A_iU,A_jV}"']
 &\partial_*(A_iU\otimes A_jV).
\end{tikzcd}
\]
By the observation following
\eqref{eq:stabilization-substitution}, the left vertical
map in arity $i+j$ is the Day convolution of the
derivative identifications used in
\eqref{eq:classification}.
The right vertical map is an equivalence in arity $i+j$
by the same observation, since $U\wedge V$ is
$(i+j)$-reduced and the tensor product of the stable
adjoints is a $P_{i+j}$-equivalence by
\eqref{eq:leading-stabilization} and Lemma~\ref{standard}.
Thus Lemma~\ref{stable-product-comparison} identifies
the composite along the left and bottom in arity $i+j$
with the derivative of the equivalence
\[
 p_!(\partial_iU\star\partial_jV)
 \simeq A_iU\otimes A_jV
\]
obtained from that lemma and \eqref{eq:classification},
precomposed with the multilinearized unit.

Apply this square to $R_iQ$ and $R_jQ'$.
By the same observation, the lax structure map for
$\Sigma^\infty$ followed by the derivative of the
stable adjoint for $R_{i+j}Q''$ gives
the identification
$\partial_{i+j}R_{i+j}Q''\simeq\partial_{i+j}A_{i+j}Q''$
used in \eqref{eq:classification}.
By the definition of $\beta_{i,j}$ in Lemma~\ref{stable},
under homogeneous classification, $\beta_{i,j}$ is thus
identified with the arity-$(i+j)$ component of
\[
 \partial_*R_iQ\star\partial_*R_jQ'
 \xrightarrow{c_{R_iQ,R_jQ'}}
 \partial_*(R_iQ\wedge R_jQ')
 \longrightarrow\partial_*R_{i+j}Q'',
\]
where the last map is induced by the filtered pairing.

Since the composite
\[
 R_iQ\wedge R_jQ'\longrightarrow
 R_{i+j}Q''\longrightarrow Q''
\]
agrees with the restriction of $\mu$, and the maps
$R_iQ\to Q$, $R_jQ'\to Q'$, and $R_{i+j}Q''\to Q''$
induce equivalences on the $i$th, $j$th, and $(i+j)$th
derivatives, respectively,
naturality of $c_{U,V}$ identifies this component with
$\widetilde b_{i,j}$, proving commutativity of the
asserted square.
\end{proof}

\subsection{Freeness and the first derivative}
We now take $Q=Q'=Q''=\Omega$
and let $\mu$ be the Samelson pairing, which fixes $b$ and $b_{i,j}$
from Proposition~\ref{module-pairing}. The right-module action
induces an equivalence of right $\partial_*\id$-modules
\cite[Proposition~2.42(1)]{BlansBlomProduct}
\begin{equation}\label{eq:loop-derivative}
 \partial_1\Omega\circ\partial_*\id\xrightarrow{\sim}\partial_*\Omega,
\end{equation}
where we use the canonical equivalence $\partial_1\Omega\simeq\mathbb S^{-1}$. In other words, $\partial_\ast \Omega$ is the free right module on $\mathbb{S}^{-1}$ concentrated in degree $1$.
Under the chosen equivalence $\partial_*\id\simeq\sLie$,
operadic suspension identifies $\Lie$ with the aritywise
tensor product of $\partial_*\id$ and the operad $S_1$, whose $n$th term is
$F_{\Sp}((\mathbb S^{-1})^{\otimes n},\mathbb S^{-1})$.
Therefore, we have equivalences
\begin{equation}\label{eq:layer-operad}
 \begin{aligned}
 \Lie(n)\otimes(\mathbb S^{-1})^{\otimes n}
 &\xrightarrow{\sim}\mathbb S^{-1}\otimes\sLie(n)
 \xrightarrow{\sim}\partial_n\Omega,\\
 \Free_\Lie(\Sigma^\infty X[-1])_n&\simeq A_n\Omega(X),
 \end{aligned}
\end{equation}
where the two equivalences in the first line are evaluation and the derivative identification, respectively, and the latter equivalence is defined by the derivative identification combined with \eqref{eq:classification}.

The spectra $\Lie(n)$ are bounded below, with free integral homology
concentrated in degree zero. The Hurewicz theorem therefore shows that they are nonequivariantly
wedges of $\mathbb{S}$. Moreover, $\pi_0\Lie$ is the integral
Lie operad \cite[Example 9.50]{Ching}.

By \eqref{eq:loop-derivative} and strong monoidality
of the free right-module functor,
$\partial_*\Omega\star\partial_*\Omega$ is free on
$\partial_1\Omega\star\partial_1\Omega$.

\begin{lemma}\label{binary-samelson}
The map $b_{1,1}:\partial_1\Omega\otimes \partial_1\Omega\to \partial_2\Omega$ is an equivalence.
\end{lemma}
\begin{proof}
Both the source and target
of $b_{1,1}$ are equivalent to $\mathbb S^{-2}$,
so $b_{1,1}$ has some integer degree, a priori defined up to a sign. Let $x,y\in\pi_1\Omega(S^2\vee S^2)$ be the classes of
the wedge inclusions. By \cite[Theorem A]{Hilton}, the
Samelson product $[x,y]$ generates an infinite cyclic
direct summand of $\pi_2\Omega(S^2\vee S^2)$.

Since $R_3\Omega(S^2\vee S^2)$ is $2$-connected, we have
\[
 \pi_2D_2\Omega(S^2\vee S^2)
 \xleftarrow{\sim}\pi_2R_2\Omega(S^2\vee S^2)
 \longrightarrow\pi_2\Omega(S^2\vee S^2).
\]
The filtered Samelson pairing lifts $[x,y]$ to
$\pi_2R_2\Omega(S^2\vee S^2)$. By the construction of $\beta_{1,1}$ in Lemma~\ref{stable}
and its identification with $b_{1,1}$ in
Proposition~\ref{module-pairing}, the image of this lift in
$\pi_2D_2\Omega(S^2\vee S^2)$ is divisible by the degree
of $b_{1,1}$. Hence so is $[x,y]$, and this degree
must be $\pm1$.
\end{proof}

\begin{proposition}\label{equivariance}
Under \eqref{eq:layer-operad}, the pairings $\beta_{i,j}$
agree with the bracket on the free spectral Lie algebra
defined by 
a generator $\lambda \in \pi_0\Lie(2)$.
\end{proposition}
\begin{proof}
By the universal property of free right modules,
the map $b$ is obtained by applying
$(-)\circ\partial_*\id$ to the induction--restriction
adjoint of $b_{1,1}$ and then applying the right-module
action.
Thus, under \eqref{eq:loop-derivative} and
$\partial_*\id\simeq\sLie$, the maps $b_{i,j}$
are the composites
\[
 \begin{aligned}
 (\mathbb S^{-1})^{\otimes2}\otimes\sLie(i)\otimes\sLie(j)
 &\xrightarrow{b_{1,1}\otimes\id}
 \mathbb S^{-1}\otimes\sLie(2)\otimes\sLie(i)\otimes\sLie(j)\\
 &\longrightarrow\mathbb S^{-1}\otimes\sLie(i+j),
 \end{aligned}
\]
where we have reordered the factors in the source
using the symmetry of the tensor product and the
last map is induced by operadic composition.

Let $\lambda:\mathbb S\to\Lie(2)$ be the map such that
$b_{1,1}$ is the composite
\[
 (\mathbb S^{-1})^{\otimes2}
 \xrightarrow{\lambda\otimes\id}
 \Lie(2)\otimes(\mathbb S^{-1})^{\otimes2}
 \xrightarrow{\sim}\mathbb S^{-1}\otimes\sLie(2),
\]
where the second map is the evaluation equivalence
in \eqref{eq:layer-operad}.
By Lemma~\ref{binary-samelson}, $\lambda$ represents
a generator of $\pi_0\Lie(2)$.

Since $\Lie=\sLie\otimes S_1$, its operadic composition
is given by composition in $\sLie$ and in $S_1$.
By definition of composition in the endomorphism operad
$S_1$, the following square of
$\Sigma_i\times\Sigma_j$-spectra commutes:
\[
 \begin{tikzcd}[column sep=large,row sep=large]
 \Lie(i)\otimes\Lie(j)\otimes
 (\mathbb S^{-1})^{\otimes(i+j)}
\arrow[r,"{\lambda\circ(-,-)\otimes\id}"]
 \arrow[d,"\sim"']
 &\Lie(i+j)\otimes(\mathbb S^{-1})^{\otimes(i+j)}
 \arrow[d,"\sim"]\\
 (\mathbb S^{-1})^{\otimes2}\otimes\sLie(i)\otimes\sLie(j)
 \arrow[r,"b_{i,j}"']
 &\mathbb S^{-1}\otimes\sLie(i+j),
 \end{tikzcd}
\]
where the vertical maps are induced by the evaluation
equivalences in \eqref{eq:layer-operad}.

By Proposition~\ref{module-pairing}, tensoring the
bottom map with $(\Sigma^\infty X)^{\otimes(i+j)}$,
taking $\Sigma_i\times\Sigma_j$-homotopy orbits and
passing to $\Sigma_{i+j}$-homotopy orbits in the target
gives $\beta_{i,j}$.
Applying the same construction to the top map gives
the operation represented by $\lambda$ on the $i$th
and $j$th summands of the free $\Lie$-algebra.
Commutativity of the square therefore gives the desired
identification under \eqref{eq:layer-operad}.
\end{proof}

\begin{proof}[Proof of the main theorem]
Applying Corollary~\ref{leibniz} to the Samelson
pairing $\mu:\Omega\wedge\Omega\to\Omega$ gives
natural bilinear pairings
\[
 E_r^{p,i}(X)\otimes E_r^{q,j}(X)
 \longrightarrow E_r^{p+q,i+j}(X)
\]
satisfying the asserted Leibniz rule. The connectivity
estimates at the end of Section~\ref{sec:multiplicative}
ensure that these pairings are defined in all degrees.

By Lemma~\ref{stable}, the pairing on the first page
is induced on homotopy groups by $\beta_{i,j}$.
Proposition~\ref{equivariance} identifies $\beta_{i,j}$,
under \eqref{eq:layer-operad}, with the restriction
of the bracket on the free spectral Lie algebra
$\Free_\Lie(\Sigma^\infty X[-1])$ to its $i$th and
$j$th weights. This proves the first assertion.

Since $\pi_0\Lie$ is the integral Lie operad,
the operation represented by $\lambda$ satisfies
antisymmetry and the Jacobi identity in $\pi_0\Lie$.
The corresponding identities on the homotopy groups
of a $\Lie$-algebra acquire the usual Koszul signs
from the symmetry isomorphisms of spheres.
Consequently, the first-page bracket is a graded
Lie bracket. Both relations then descend to $E_r$, since the differential on each page is a derivation.
Finally, strong convergence (as a Lie algebra) was established at the
end of Section~\ref{sec:multiplicative}.
\end{proof}

\section{The Lie algebras \texorpdfstring{$E_r(S^n)$}{of the spectral sequence of a sphere}}\label{sec:applications}
We give an elementary argument that demonstrates most Lie brackets vanish for the spectral sequence of a sphere. The first two results hold over any $E_\infty$-ring spectrum $R$, and tensor products are implicitly over $R$. Write $\Free_\Lie(Y\oplus X)_{(1,j)}$ for the summand with one input from $Y$ and $j$ inputs from $X$.

\begin{lemma}\label{distinguished}
For $R$-modules $Y,X$, the iterated bracket $(y,x_1,\ldots,x_j)\mapsto[\cdots[[y,x_1],x_2],\ldots,x_j]$ induces an equivalence
\[
 Y\otimes X^{\otimes j}\xrightarrow{\sim}\Free_\Lie(Y\oplus X)_{(1,j)}.
\]
\end{lemma}
\begin{proof}
The $\Sigma_j$-translates of
$[\cdots[[a,x_1],x_2],\ldots,x_j]$
form an integral basis of $\pi_0\Lie(j+1)$
\cite[\S5.6.2]{Reutenauer}. Since $\Lie(j+1)$ is nonequivariantly a wedge of degree-zero spheres, the map $\Sigma^\infty_+\Sigma_j\to\Lie(j+1)$ induced by this iterated bracket is an equivalence of $\Sigma_j$-spectra, where $\Sigma_j$ fixes the distinguished input $a$. Base change to $R$, tensor with $Y\otimes X^{\otimes j}$, and take homotopy orbits to obtain the asserted equivalence.
\end{proof}

\begin{proposition}\label{prop:bracket-factorization}
Let $X$ be an $R$-module and $L_i=\Free_\Lie(X)_i$. For all $i,j\geq1$, the bracket factors naturally as
\[
 L_i\otimes L_j\longrightarrow X^{\otimes(i+j)}\longrightarrow L_{i+j},
\]
where the second map is the iterated bracket.
\end{proposition}
\begin{proof}
Applying Lemma~\ref{distinguished} with $Y=L_i$, and using the map of free algebras induced by $L_i\oplus X\to\Free_\Lie X$, gives the factorization
\begin{equation}\label{eq:factor}
 L_i\otimes L_j\longrightarrow\Free_\Lie(L_i\oplus X)_{(1,j)}\xrightarrow{\sim}L_i\otimes X^{\otimes j}\longrightarrow L_{i+j},
\end{equation}
where the last map iterates the bracket. By the same argument with $Y=X$, and by antisymmetry,
the bracket $L_i\otimes X\to L_{i+1}$ factors as
\[
 L_i\otimes X\longrightarrow X^{\otimes(i+1)}
 \longrightarrow L_{i+1},
\]
where the second map is the iterated bracket.
Since the last map in \eqref{eq:factor} is obtained
by applying the bracket $L_i\otimes X\to L_{i+1}$
and then iterating the bracket with the remaining
$j-1$ copies of $X$, tensoring the above factorization
with $X^{\otimes(j-1)}$ gives a factorization
\[
 L_i\otimes X^{\otimes j}
 \longrightarrow X^{\otimes(i+j)}
 \longrightarrow L_{i+j},
\]
where the second map is again the iterated bracket.
Combining this with \eqref{eq:factor} proves the assertion.
\end{proof}

\begin{corollary}\label{prop:sphere-brackets}
Let $n\geq2$. On every page of the shifted Goodwillie spectral sequence of $S^n$, the bracket between weights $i$ and $j$ vanishes except possibly when $(i,j)=(1,1)$ or when $n$ is even and $(i,j)\in\{(1,2),(2,1)\}$.
\end{corollary}
\begin{proof}
Write $L_m=\Free_\Lie(\mathbb S^{n-1})_m$ as in the preceding proposition. Let $x\in\pi_{n-1}L_1$ be the fundamental class and define $b_1=x$, $b_{m+1}=[b_m,x]$. By Proposition~\ref{prop:bracket-factorization}, the bracket $L_i\otimes L_j\to L_{i+j}$ factors through $\mathbb S^{(i+j)(n-1)}$ with the second map representing $b_{i+j}$. It suffices to show $b_3=0$ for odd $n$ and $b_4=0$ for even $n$.

The Jacobi identity gives $3b_3=0$. If $n$ is odd, antisymmetry gives $2b_2=0$, so $2b_3=0$ and hence $b_3=0$. If $n$ is even, Jacobi and antisymmetry give
\[
 -2b_4=2[x,[x,b_2]]=[b_2,b_2].
\]
Since $b_2$ has even degree, $2[b_2,b_2]=0$, so $4b_4=0$. But $3b_4=[3b_3,x]=0$, whence $b_4=0$. All longer iterated brackets vanish recursively. The bracket on each page is induced from the preceding one, so the vanishing on $E_1$ implies the assertion on all pages.
\end{proof}

\bibliographystyle{abbrv}
\bibliography{gss_references,gss_chain_rule_references}
\end{document}